\documentclass[12pt]{amsart}
\usepackage[margin=0.9in]{geometry}
\usepackage{amscd, amssymb, amsmath, wasysym}
\usepackage{graphicx}
\usepackage{amsfonts}
\usepackage{mathrsfs}    
\usepackage{mathtools}
\usepackage{eucal}     
\usepackage{latexsym}   
\usepackage{verbatim}   
\usepackage[all]{xy}   
\usepackage{tikz-cd}
\usepackage[dvipsnames]{xcolor}
\usepackage{bookmark}

\newcommand{\CC}{\mathbb{C}}  

\newcommand{\PP}{\mathbb{P}}   

\newcommand{\cO}{\mathcal{O}}
\newcommand{\cE}{\mathcal{E}}
\newcommand{\cV}{\mathcal{V}}
\newcommand{\cC}{\mathcal{C}}
\newcommand{\cI}{\mathcal{I}}
\newcommand{\cusp}{\mathrm{cusp}}
\newcommand{\ord}{\mathrm{ord}}

\DeclareMathOperator{\Sym}{Sym}
\DeclareMathOperator{\Hilb}{Hilb}
\DeclareMathOperator{\Spec}{Spec}
\DeclareMathOperator{\rank}{rank}

\theoremstyle{plain}
\newtheorem{prop}{Proposition}[section]
\newtheorem{lem}[prop]{Lemma}
\newtheorem{rmk}[prop]{Remark}

\newtheorem{cor}[prop]{Corollary}
\newtheorem{thm}[prop]{Theorem}

\newtheorem*{prop*}{Proposition}
\newtheorem*{lem*}{Lemma}
\newtheorem*{sublem*}{Sublemma}
\newtheorem*{cor*}{Corollaire}
\newtheorem*{thm*}{Theorem}
\newtheorem*{hypo*}{Hypothesis}
\newtheorem*{question*}{Question}
\newtheorem*{conjecture*}{Conjecture}
\newtheorem*{scholum*}{Scholum}
\newtheorem{defn}[prop]{Definition}
\newtheorem*{defn*}{Definition}

\theoremstyle{slanted}

\newtheorem*{ex*}{Example}
\newtheorem*{exs*}{Examples}

\newtheorem*{rmk*}{Remark}
\newtheorem*{rmks*}{Remarks}

\newtheorem*{notation*}{Notation}

\theoremstyle{definition}

\newtheorem{claim}{Claim}
\newtheorem*{ack}{Acknowledgment}

\title{Quadratic generation for general projections of generic canonical curves}
\author{Li Li}
\address{Center for Complex Geometry, Institute for Basic Science (IBS), 55 Expo-ro, Yuseong-gu, Daejeon 34126, Republic of Korea}
\email{lili@ibs.re.kr}
\date{\today}

\begin{document}

\thanks{The author is supported by the Institute for Basic Science (IBS-R032-D1).}

\begin{abstract} 
The non-complete embeddings of algebraic varieties and their syzygies have drawn attention since the 1990s. The research in syzygies of non-complete linear systems may provide examples to help to understand the Eisenbud-Goto conjecture. Moreover, the projection problems themselves are interesting. For example, we could care about the relation between the Betti table of the projected variety and the original one. In this paper, I show that for a generic canonical curve $C\subset\PP^{g-1}$ of genus $g\geq8$, and a generic point $p\in\PP^{g-1}$, the projected curve $C'$ of $C$ away from $p$ is cut out by quadrics ideal-theoretically. I will also give the condition on the projection center such that the quadric generation result holds.
\end{abstract}
\maketitle

\section{Introduction}\label{sec:intro}
Throughout the paper, we work over the complex number field $\CC$. Let \mbox{$C\subset\PP^{g-1}=\PP H^0(C,\omega_C)^\vee$} be a canonical curve of genus $g$ embedded via the canonical line bundle $\omega_C$. Let $p\in \PP^{g-1}\setminus C$ be a generic point. There is a projection map 
$$\pi_p:\PP^{g-1}\dashrightarrow \PP H^0(C,\omega_{C})^\vee/\langle p \rangle$$
away from $p$. The image of $C$ under $\pi_p$ is denoted by $C'$. If $p$ is outside the first secant variety $\Sigma_1(C)$ of $C$, then $C'\cong C$, which is our interested case in this paper. For the notions of the secant varieties, one may refer to \cite{ENP20}

The projection $\pi_p$ corresponds to an inclusion
$$\ker(p)=:V\subset H^0(C,\omega_C)$$
of vector spaces. The projection $C'$ can be regarded as the image of $C$ under the linear subsystem $V\subset H^0(C,\omega_C)$. We have $I(C')=I(C)\cap\Sym^\bullet V$, where $\Sym^\bullet V$ is regarded as a subring of $\Sym^\bullet H^0(C,\omega_C)$.

The research of the non-complete projection can be dated to \cite{Bir96}, in which the abelian varieties were investigated. Syzygies of the graded cohomology module $\bigoplus\limits_{n} H^0(X,\cO_X(n))$ for the non-complete embedding $X\subset\PP^N$ were investigated in, for example, \cite{KP05,CKP08}. Syzygies of the coordinate ring of a projected curve with very large degree were investigated by \cite{LP13}. For the case $p\in X$, the so-called inner projection, it was investigated in \cite{CKK06,HK12}. 

In \cite{Li24}, it was shown that for a generic canonical curve $C$ of genus $g\geq8$, $C'$ is cut out by quadrics set-theoretically, and in particular, ideal-theoretically when $g=8$.  In this paper, we will show the following theorem which means that $C'$ is cut out by quadrics ideal-theoretically:
\begin{thm}\label{thm:main}
    Assume that $C\subset\PP^{g-1}$ is a generic canonical curve of genus $g\geq8$. Take $p\in \PP H^0(C,\omega_C)^\vee$ generic and let $C'$ be the image of $C$ under the projection $\pi_p$ and define \mbox{$V=\ker(p)$}. Then $C'$ is ideal-theoretically generated by quadrics. In other words, the multiplication map
    $$I_2(C')\otimes V\longrightarrow I_3(C')$$
    is surjective.
\end{thm}
The proof will be conducted via the induction on the genus. For a generic canonical curve $C\subset\PP^{g-1}$ of genus $g$, suppose that its projection away from a generic point $p\in\PP^{g-1}$ is cut out by quadrics. Let $C^\cusp$ be the image of the complete linear system $|\omega_C(2u)|$ for a generic $u\in C$. Then ${C}^\cusp$ is a cuspidal curve of arithmetic genus $g+1$. Its cusp is the image of the chosen point $u$. The global section group $H^0(C^\cusp,\omega_{C^\cusp})$ of the canonical linear system is naturally isomorphic to $H^0(C,\omega_C(2u))$. For a cubic in the ideal of the generic projection of ${C}^\cusp$, we will eliminate the extra meromorphic section in $H^0({C}^\cusp,\omega_{{C}^\cusp})\setminus H^0(C,\omega_C)$. Finally we obtain a cubic consisting of variables in a codimension $1$ subspace of $H^0(C,\omega_C)$. Such a cubic is generated by quadrics by the inductive hypothesis. As we already proved for a $1$-cuspidal curve, the conclusion holds for a generic curve by the degeneration. The initial assertion is that of genus $8$, which has been solved in \cite{Li24}.

The condition on the projection center such that the projection of a generic canonical curve away from it is cut out by quadrics will be also given. There is a $g^2\times\frac{(g-1)(g-3)(g-5)}{3}$ matrix $D$ whose entries are linear sections in $H^0(C,\omega_C)$ such that the following theorem holds:
\begin{thm}\label{thm:projcenter}
    Let $C$ be a generic canonical curve of genus $g\geq8$ and $p\in H^0(C,\omega_C)^\vee$. The projected curve $C'$ is ideal-theoretically cut out by quadrics if and only if
    $$p\in\PP^{g-1}\setminus V(I_{(g-1)(g-3)}(D)),$$
    where $I_r(D)$ is the ideal generated by $r\times r$ minors of $D$.
\end{thm}
Note that it is not a priori known that $I_{(g-1)(g-3)}(D)$ is non-zero. Therefore, Theorem \ref{thm:projcenter} alone does not imply the quadric generation of a generic projection of a generic canonical curve.

\subsection*{Organization of the paper} In Section \ref{sec:cusp}, I give an introduction on the cuspidal canonical curves. In Section \ref{sec:degen}, we see that to prove the quadric generation of a generically projected generic canonical curve of genus $g$, it suffices to check that for a projection of $1$-cuspidal canonical curve of arithmetic genus $g$. In Section \ref{sec:quad}, Theorem \ref{thm:main} is proved. In Section \ref{sec:projcenter}, we discuss the condition on the projection center and give the proof of Theorem \ref{thm:projcenter}.

\begin{ack}
    I thank Professor Gavril Farkas for the helpful discussions and advice. ChatGPT 6.3 Astra Pro was used in searching for the references, supplementing the details, and finding the condition on the projection center. I have verified the validity of the ideas provided by AI. The paper was typed manually, and I take full responsibility for its contents.
\end{ack}

\section{Cuspidal canonical curves}\label{sec:cusp}
Let $C\subset\PP^{g-1}$ be a smooth canonical curve of genus $g$. Take $u\in C$ a generic point. The complete linear system $|\omega_C(2u)|$ gives a map
$$\gamma:C\longrightarrow\PP^g.$$
Its image is denonted by $C^\cusp$. We can see that $C^\cusp$ is cuspidal at $u':=\gamma(u)$. In fact, we have 
$$H^0(C,\omega_C(2u))=\langle s \rangle\oplus H^0(C,\omega_C),$$
where $s\in H^0(C,\omega_C(2u))\setminus H^0(C,\omega_C)$. As a section on $C$, we can write
$$s=\big(\frac{1}{t^2}+\frac{a_{-1}}{t}+a_0+a_1t+\dots\big)dt,$$
where $t$ is the local uniformizer around $u$.
Since we have
\begin{eqnarray*}
     h^0(C,\omega_C)&=&g,\\
     h^0(C,\omega_C(-u))&=&g-1,\\
     h^0(C,\omega_C(-2u))&=&g-2,
\end{eqnarray*}
we can choose the following sections of $H^0(C,\omega_C)$:
\begin{eqnarray*}
    x_0&=&(1+b_1t+\dots)dt\\
    x_1&=&(t+c_2t^2+\dots)dt\\
    x_i&=&t^2f_i(t)dt ~~\text{for $f_i(t)\in\CC[t],2\leq i\leq g-1$}.
\end{eqnarray*}
such that locally at $u$ the map $\gamma$ becomes
$$t\mapsto[a(t):t^2f_0(t):t^3f_1(t):t^4f_2(t):\dots:t^4f_{g-1}(t)],$$
where $a(0),f_0(0),\dots,f_{g-1}(0)$ are all nonzero. When passing to the series ring $\CC[[t]]$, the morphism is locally given by $t\mapsto(t^2,t^3)$, which corresponds to a cusp.
\begin{rmk}\label{rmk:res}
    In fact, for the non-holomorphic section $s$, we have $a_{-1}=0$ since $\mathrm{Res}_u(s)=0$.
\end{rmk}
   The next proposition gives the description on the global sections of the canonical sheaf on $C^\cusp$ as well as the arithmetic genus:
\begin{prop}\label{prop:genus}
    The arithmetic genus of $C^\cusp$ is $g+1$. More accurately, we have the identification of global section groups $H^0(C^\cusp,\omega_{C^\cusp})\cong H^0(C,\omega_C(2u))$.
\end{prop}
\begin{proof}
    Let $\nu=\gamma|_C:C\longrightarrow C^\cusp$ be the normalization. There is an exact sequence:
    $$0\longrightarrow \cO_{C^\cusp}\longrightarrow \nu_*\cO_{C}\longrightarrow \CC(u')\longrightarrow0.$$
    Then we have $\chi(\nu_*\cO_{C})=\chi(\cO_{C^\cusp})+\chi(\CC(u'))$, which implies that $h^1(C^\cusp,\cO_{C^\cusp})=g+1$. The arithmetic genus is concluded.
    
    Tensoring the exact sequence with $\omega_{C^\cusp}$, we have
    $$0\longrightarrow \omega_{C^\cusp}\longrightarrow \nu_*\cO_{C}\otimes\omega_{C^\cusp}\longrightarrow \CC(u')\otimes \omega_{C^\cusp}\longrightarrow0.$$
    By projection formula, we have
    $$\nu_*\cO_{C}\otimes\omega_{C^\cusp}\cong\nu_*\nu^*(\omega_{C^\cusp}).$$
    Therefore we obtain an inclusion
    $$\omega_{C^\cusp}\hookrightarrow\nu_*\nu^*(\omega_{C^\cusp}).$$
    On the other hand, $\nu|_{C\setminus\{u\}}$ is an isomorphism. Hence we can write $\nu^*(\omega_{C^\cusp})=\omega_C(mu)$ for some integer $m$. By comparing the degrees, we have $m=2$.
\end{proof}
Finally we give the $2$-normality of $C^\cusp$ 
\begin{prop}\label{prop:normality}
   The canonical cuspidal curve $C^\cusp\subset\PP^{g-1}$ is $2$-normal, meaning that the morphism
$$\Sym^2H^0(C^\cusp,\omega_{C^\cusp})\longrightarrow H^0(C^\cusp,2\omega_{C^\cusp})$$
is surjective.
\end{prop}
\begin{proof}
    Write
    $$s=\big(\frac{1}{t^2}+a_0+a_1t+\dots\big)dt$$
    as before and suppose that
    $$x=(b_0+b_1t+\dots)dt$$
    is a holomorphic section. Then we have
    $$sx=\big(\frac{b_0}{t^2}+\frac{b_1}{t}+f(t)\big)(dt)^2$$
    for some $f(t)\in\CC[t]$. Note that $h^0(C,2\omega_C)=3g-3$ and $h^0(C^\cusp,2\omega_{C^\cusp})=3g$. Hence, it is sufficient to find $3$ linearly independent sections modulo $H^0(C,2\omega_C)$. We can take $x_0$ and $x_1$ in $H^0(C,\omega_C)$ such that
    $$\ord_u(x_0)=0 ~~\text{and } \ord_u(x_1)=1.$$
    We obtain the qualified sections $s^2,sx_0$ and $sx_1$.
\end{proof}
It is not hard to see that $2$-normality implies $m$-normality for all $m\geq3$. The $m$-normality is applied in the deduction of the fact that to show the quadric generation of a generically projected generic canonical curve, it suffices to give an example of projected $1$-cuspidal canonical curve.

\section{Degeneration via Hilbert schemes}\label{sec:degen}

In this section, we see that a projected $1$-cuspidal canonical curve of arithmetically genus $g$ is in the closure of the locus of projected smooth canonical curves of the Hilbert scheme $\Hilb_{g-2}^{h(t)}$ parametrizing the varieties in $\PP^{g-2}$ with the Hilbert polynomial \mbox{$h(t)=(2g-2)t-g+1$}, and that quadric generation is an open condition in the open neighborhood of that projected curve.

Let $S$ be the locus of non-special smooth curves in $\Hilb_{g-2}^{h(t)}$. Define
$$U:=\{s\in S|H^1(\PP^{g-2},\cI_{X_s}(d))=0,d=2,3\}.$$ 
Let $X\subset \PP^{g-2}\times U$ be the universal family and $\xi:X\longrightarrow U$ be the projection on the second component. We have already seen that $C^\cusp$ is $2$-normal. Then its generic projection \mbox{$C':=\pi_p(C^\cusp)$} is also $2$-normal, by \cite{AR02}. Hence we have $[C']\in \overline{U}$. Consider the multiplication map
$$\phi:\xi_*\cI_X(2)\otimes\xi_*\cO_{\PP^{g-2}\times U}(1)\longrightarrow\xi_*\cI_X(3).$$
By Grauert's Theorem, $\xi_*\cI_{X}(d)$ is locally free for $d=2,3$ and
$$\xi_*\cI_{X}(d)|_s=H^0(\PP^{g-2},I_{X_s}(d)).$$
By the semi-continuity of the cohomology, the surjectivity of $\phi$ at one point $s=[C']$ implies that in a neighborhood of $s$. We are left to show two things. First, $S$ is irreducible, and second, the projected $1$-cuspidal curve is in $\overline{S}$.

For the first claim, $S$ is exactly the $Z'(2g-2,g;g-2)$ in \cite{Bal84} in which a brief explanation on its irreducibility is given after Definition 1. For the second one, we need to show that there exists a smooth degeneration and the canonical bundle and the projection center are extended via the degeneration. By \cite{MRV}, there is a family of curves $\cC\longrightarrow B$ over $B=\Spec\CC[[t]]$ such that $\cC_{(t)}=C^\cusp$ at the central fiber and $\cC_\eta$ is smooth for the generic point $\eta$. For easier understanding, one can think about the one parameter smoothing $y^2=x^3+t$. The formation of the relative dualizing sheaf $\omega_{\cC/B}$ commutes with arbitrary base change by \cite{Sta} Lemma 109.19.3. Hence the canonical linear series extends. Finally, take a basis $x_1,\dots,x_{g-1}$ of $\ker(p)$ and extend to a basis $x_0,x_1,\dots,x_{g-1}$ of $H^0(C^\cusp,\omega_{C^\cusp})$. Since $B$ is the spectrum of a local ring, the basis $x_0,x_1,\dots,x_{g-1}$ are lifted to a basis
$$\widetilde{x}_0,\dots,\widetilde{x}_g$$
of $\cE:=f_*\omega_{\cC/B}$. We define the subbundle
$$\bigoplus\limits_{i=1}^{g-1}\cO_B \widetilde{x_i}=:\cV\subset\cE.$$
Then the lifted sections define an embedding
\begin{eqnarray*}
    \Phi:\cC&\longrightarrow&\PP_B(\cV^\vee)\cong\PP^{g-2}\times B\\
    x&\longmapsto&([\widetilde{x}_1(s):\dots:\widetilde{x}_{g-1}(s)],f(x))
\end{eqnarray*}
such that $\cV|_{(t)}=\ker(p)$ and $\Phi|_{(t)}$ is the embedding $C^\cusp\hookrightarrow\PP\ker(p)^\vee$.

We summarize the discussions above into the following:
\begin{cor}\label{cor:degen}
    If $\phi|_s$ is surjective for some $s=[C']\in \overline{U}$, then there is some open neighborhood 
    $$s\in V\subset\overline{U}$$
    such that $\forall s'\in V$, the fiber map $\phi|_{s'}$ is surjective.
\end{cor} 


\section{Quadric generation}\label{sec:quad}
Before proceeding to the theorem, we introduce some notations and conclusions in linear algebra. Let $V$ be a vector space and take $F\in\Sym^2 V$. There is a unique symmetric bilinear map
$$B_F:V^\vee\otimes V^\vee\longrightarrow k$$
corresponding to $F$, meaning that $F(v)=B_F(v,v),\forall v\in V^\vee$. For $p\in V^\vee$, we have the following definition:
\begin{defn}\label{def:der}
    The derivative $\partial_p:\Sym^2 V\longrightarrow V$ at $p$ is the linear assignment
    $$F\longmapsto B_F(p,-).$$
\end{defn}
It is not hard to observe the following property:
\begin{prop}\label{prop:derkernel}
    With previous conventions, we have $\ker\partial_p=\Sym^2\ker(p)$.
\end{prop}
Next, we have the invariance of the derivative under the restriction to the subspace. Suppose $p,q\in V^\vee$ and let $\pi_q:V^\vee\longrightarrow V^\vee/\langle q \rangle=\ker(q)^\vee$ be the projection. Then we have:
\begin{prop}\label{prop:derproj}
    Assume that $F\in\Sym^2 \ker(q)$. Then $\partial_p(F)=\partial_{\pi_q(p)}(F)$.
\end{prop}

We turn to the proof of Theorem \ref{thm:main}. It was shown in \cite{Li24} that Theorem \ref{thm:main} holds for $g=8$. Let $C$ be a generic curve of genus $g\geq9$. Let $u\in C$ be a generic point on the curve. We obtain a cuspidal curve $C^\cusp$ as the image of $C$ under the linear system $|\omega_C(2u)|$. Take \mbox{$p\in H^0(C^\cusp,\omega_{C^\cusp})^\vee$} a generic point. Denote the image of $u$ by $u'$. By Proposition \ref{prop:derkernel}, the space of all quadric ideals of $\pi_p(C)$ is $I_2(C)\cap\ker(\partial_p)$. We have the following claims:
\begin{claim}\label{claim1}
    For $p\in\PP H^0(C^\cusp,\omega_{C^\cusp})^\vee$ generic, the linear map
    $$\partial_{p}:I_2(C^\cusp)\longrightarrow H^0(C^\cusp,\omega_{C^\cusp})$$
    is surjective.
\end{claim}
This is to say that the Jacobian matrix of quadric generators of the ideal of $C^\cusp$ has full rank at a generic point $p\in\PP H^0(C^\cusp,\omega_{C^\cusp})^\vee$.
\begin{claim}\label{claim2}
    For $p\in\PP H^0(C^\cusp,\omega_{C^\cusp})^\vee$ generic, the linear map
    $$\partial_p:I_2(C^\cusp)\cap\ker(\partial_{u'})\longrightarrow H^0(C,\omega_C)$$
    is surjective.
\end{claim}
To prove this claim, first note that $\ker(u')=H^0(C,\omega_C)$. This can be seen from the decomposition $H^0(C^\cusp,\omega_{C^\cusp})=\langle s \rangle\oplus H^0(C,\omega_C)$, where $s\in H^0(C^\cusp,\omega_{C^\cusp})\setminus H^0(C,\omega_C)$, by Proposition \ref{prop:genus}. Locally at $u'$, we may assume that
$$s=\big(\frac{1}{t^2}+a_0+a_1t+\dots\big)dt,$$
where $t$ is the uniformalized parameter. Therefore, for a basis $x_1,\dots,x_g$ of $H^0(C,\omega_C)$, we have
$$[s(u'):x_1(u'):\dots:x_g(u')]=[1:0:\dots:0].$$
Hence $\partial_p:I_2(C^\cusp)\cap\ker(\partial_{u'})\longrightarrow H^0(C,\omega_C)$ can be regarded as $\partial_{p}|_{I_2(C)}:I_2(C)\longrightarrow H^0(C,\omega_C)$. By Proposition \ref{prop:derproj}, it is the same as $\partial_{\pi_{u'}(p)}:I_2(C)\longrightarrow H^0(C,\omega_C)$. The genericity of $p$ implies that of $\pi_{u'}(p)$ since $u'$ is a fixed point. The surjectivity is from the full rank of the Jacobian matrix of quadric generators of $C$ at the generic point $\pi_{u'}(p)$.
\begin{claim}\label{claim3}
    The image of the linear map
    $$\partial_{u'}:I_2(C^\cusp)\longrightarrow H^0(C^\cusp,\omega_{C^\cusp})$$
    has dimension $g-2$. Its image is exactly isomorphic to $H^0(C,\omega_C(-2u))$.
\end{claim}
The image is contained in $H^0(C,\omega_{C})$ because given $F\in I_2(C^\cusp)$, $\partial_{u'}(F)(u')=F(u')=0$ by Definition \ref{def:der}, and we have $\ker(u')=H^0(C,\omega_C)$. Since $u'$ is locally a cusp, its image must be contained in $H^0(C,\omega_C(-2u))$ by the orders of the pole. They have to coincide by dimension.
\begin{claim}\label{claim4}
    The restriction map
    $$\partial_{u'}:I_2(C^\cusp)\cap\ker(\partial_p)\longrightarrow H^0(C,\omega_C(-2u))\cap\ker(p)$$
    is surjective
\end{claim}
For $F\in\ker(\partial_p)$, we have
$$\partial_{u'}(F)(p)=B_F(u',p)=B_F(p,u')=(\partial_p F)(u')=0.$$
Hence, the restriction map is well-defined. To see the surjectivity, note the following facts:

Claim \ref{claim1} implies that
$$\dim I_2(C^\cusp)-\dim I_2(C^\cusp)\cap\ker\partial_{p}=g+1.$$

Claim \ref{claim2} implies that 
$$\dim I_2(C^\cusp)\cap\ker\partial_{u'}-\dim I_2(C^\cusp)\cap\ker\partial_{u'}\cap\ker\partial_{p}=g.$$

Claim \ref{claim3} implies that
$$\dim I_2(C^\cusp)-\dim I_2(C^\cusp)\cap\ker\partial_{u'}=g-2.$$
Then we have
$$\dim I_2(C^\cusp)\cap\ker\partial_{p}-\dim I_2(C^\cusp)\cap\ker\partial_{u'}\cap\ker\partial_{p}=g-3.$$
The image has the expected dimension.

The projection away from $p$ induces the inclusions of sections
$$H^0(\omega_{C^\cusp})\longleftarrow \ker(p)=:V\longleftarrow V\cap H^0(\omega_C)=:W.$$
Define $I_d(V)=I_d(C^\cusp)\cap\Sym^d V$. We have to show that the multiplication map
$$V\otimes I_2(V)\longrightarrow I_3(V)$$
is surjective. As before we can write
$$V=W\oplus\langle s\rangle$$
for some $s\in V\setminus H^0(C,\omega_C)$. Take $F=s^2P+sQ+R$, where $F\in I_3(C^\cusp)$,$P\in W$,$Q\in\Sym^2 W$ and $R\in\Sym^3 W$. The goal is to show that $F$ is in the image of $V\otimes I_2(V)$. The strategy of the proof is to eliminate the non-holomorphic section $s$.

By counting the orders at the pole $u'$, we have $P\in H^0(C,\omega_C(-2u))$. Therefore 
$$P\in H^0(C,\omega_C(-2u))\cap\ker(p).$$
On the other hand, Claim \ref{claim4} implies that we can find $G\in I_2(V)$ such that $\partial_{u'}(G)=P$. 

Replace $F$ by $F-sG$. We may assume that $F=sQ+R$. Note that $Q$ has to have vanishing orders at least $2$ at $u$. If $Q$ is in  
$$M:=(H^0(C,\omega_C(-2u))\cap W)\cdot W\subset\Sym^2 W,$$ 
we may write $Q=\sum\limits_i F_iG_i$, where $F_i\in H^0(C,\omega_C(-2u))\cap W,G_i\in W$. By Claim \ref{claim4}, there are $P_i\in I_2(V)$ such that $\partial_{u'}(P_i)=F_i$. We may replace $F$ by $F-\sum\limits_i P_iG_i$ and reduce to the case $F\in I_3(W)$.
 
Otherwise, suppose that $Q\notin M$.  I would show that there would be a quadric generator in the form of $y^2+\sum\limits_\alpha x_\alpha y_\alpha$, where $x_\alpha\in H^0(\omega_C(-2u))\cap W,y_\alpha\in W$ and $y\in H^0(\omega_C(-u))\cap W$. By the induction hypothesis, we know that $I_3(W)$ is generated by $I_2(W)$. Therefore, we can take $G\in I_2(W)$ such that $G$ does not vanish on the tangent line of $C'$ at $\pi_p(u)$. We can take $y'\in W\setminus H^0(\omega_C(-u))$ and write
$$G=ay'^2+byy'+cy^2+\sum\limits_{1\leq\alpha\leq g-3} x_\alpha y_\alpha,$$
where $\{x_1,\dots,x_{g-3}\}$ is the basis of $H^0(\omega_C(-2u))\cap W$. The vanishing of $G$ at $\pi_p(u)$ implies that $a=0$. Since the orders of $y^2$ and $\sum\limits_{1\leq\alpha\leq g-3} x_\alpha y_\alpha$ are both at least $2$ at $\pi_p(u)$, there is $b=0$. Since $G$ does not identically vanish on the tangent line at $\pi_p(u)$, there is $c\not=0$. Now we can replace $F$ by $F-sG$ and hence, we reduce to the case $Q\in M$.

Now we already reduced to the case $F\in I_3(W)$. By the inductive hypothesis, the multiplication map
$$W\otimes I_2(W)\longrightarrow I_3(W)$$
is surjective. We summarize from the discussions above that the map
$$V\otimes I_2(V)\longrightarrow I_3(V)$$
is surjective. Then we prove the Theorem \ref{thm:main} by Corollary \ref{cor:degen}.
\section{Condition on the projection center}\label{sec:projcenter}
In this section, we give the condition on the projection center $p\in\PP H^0(C,\omega_C)^\vee\setminus C$ such that the projected curve $C':=\pi_p(C)$ is cut out by quadrics.

Let $C\subset\PP^{g-1}$ be a general canonical curve of genus $g\geq8$, and put
$$H=H^0(C,\omega_C),\qquad J=I_2(C),$$

$$Z=\ker(H\otimes J\longrightarrow\Sym^3 H).$$
For $p\in\PP H^\vee$, define
$$
\begin{aligned}
D_p:Z&\longrightarrow H\otimes H,\\
\sum_i L_i\otimes Q_i
&\longmapsto
\sum_i L_i\otimes\partial_pQ_i.
\end{aligned}
$$
Notice that $D_p$ is a matrix of size $g^2\times\dim Z$ whose entries are linear forms in the coordinates of $p$.
\begin{lem}\label{lem:kerDp}
    Denote $W=\ker(p)$. There is an identification
    $$\ker(D_p)=\ker\big(W\otimes I_2(C')\longrightarrow I_3(C')\big).$$
\end{lem}
\begin{proof}
    Assume that $Q_1,\dots,Q_N$ are basis of $I_2(C')$. Let $\gamma=\sum\limits_{i=1}^N L_i\otimes Q_i\in Z$ with $L_i\in H$. We have the identity
    $$\sum\limits_{i=1}^N L_iQ_i=0.$$
    Differentiating at $p$, we obtain that
    $$\sum\limits_{i=1}^N L_i(p)Q_i+\sum\limits_{i=1}^N L_i\partial_p Q_i=0.$$
    Suppose $\gamma\in\ker(D_p)$. Then $\gamma\in H\otimes I_2(C')$. Hence $\sum\limits_{i=1}^N L_i\partial_p Q_i=0$, which implies that
    $$\sum\limits_{i=1}^N L_i(p)Q_i=0.$$
    By the linear independence of $Q_i$, we have $L_i(p)=0$. Therefore $L_i\in W=\ker(p)$. The converse is immediate.
\end{proof}
\begin{thm}\label{thm:sec5}
    The projected curve $C'$ is ideal-theoretically cut out by quadrics if and only if
    $$p\in\PP^{g-1}\setminus V(I_{(g-1)(g-3)}(D)),$$
    where $I_r(D)$ is the ideal generated by $r\times r$ minors of $D$.
\end{thm}
\begin{proof}
   Since we have the commutative diagram

   \[\begin{tikzcd}
	0 & 0 & 0 & \\
	Z & {H\otimes I_2(C)} & {I_3(C)} & 0 \\
	{K_1} & {H\otimes\Sym^2 H} & {\Sym^3 H} & 0 \\
	{K_2} & {H\otimes H^0(2\omega_C)} & {H^0(3\omega_C)} & 0 \\
	0 & 0 & 0
	\arrow[from=1-1, to=2-1]
	\arrow[from=1-2, to=2-2]
	\arrow[from=1-3, to=2-3]
	\arrow[from=2-1, to=2-2]
	\arrow[from=2-1, to=3-1]
	\arrow[from=2-2, to=2-3]
	\arrow[from=2-2, to=3-2]
	\arrow[from=2-3, to=2-4]
	\arrow[from=2-3, to=3-3]
	\arrow[from=3-1, to=3-2]
	\arrow[from=3-1, to=4-1]
	\arrow[from=3-2, to=3-3]
	\arrow[from=3-2, to=4-2]
	\arrow[from=3-3, to=3-4]
	\arrow[from=3-3, to=4-3]
	\arrow[from=4-1, to=4-2]
	\arrow[from=4-1, to=5-1]
	\arrow[from=4-2, to=4-3]
	\arrow[from=4-2, to=5-2]
	\arrow[from=4-3, to=4-4]
	\arrow[from=4-3, to=5-3]
\end{tikzcd}\]
it is easy to obtain that
$$\dim Z=\dim K_1-\dim K_2=\frac{(g-1)(g-3)(g-5)}{3}.$$
Moreover, since $C$ is a generic canonical curve of genus $g\geq8$, it satisfies $N_2$(\cite{V02,V05}). Therefore, $C'$ is $m$ normal for $m\geq2$ by \cite{AK11} Proposition 4.1. Then we have
$$
\begin{aligned}
\dim I_2(C')&=\frac{(g-1)(g-6)}2,\\
\dim I_3(C')&=\binom{g+1}{3}-5(g-1).
\end{aligned}
$$
By Lemma \ref{lem:kerDp},
$$
\begin{aligned}
\dim\frac{I_3(C')}{W I_2(C')}
&=\dim I_3(C')-(g-1)\dim I_2(C')+\dim\ker D_p\\
&=\dim I_3(C')-(g-1)\dim I_2(C')+\dim Z-\rank D_p\\
&=(g-1)(g-3)-\rank D_p.
\end{aligned}
$$
In conclusion, the map
$$W\otimes I_2(C')\longrightarrow I_3(C')$$
is surjective if and only if $\rank D_p=(g-1)(g-3)$, or in other words,  $$p\in\PP^{g-1}\setminus V(I_{(g-1)(g-3)}(D)).$$
\end{proof}
\bibliographystyle{plain}
\bibliography{ref.bib}
\end{document}